\PassOptionsToPackage{stixpath=./}{walpuski-fonts}
\documentclass[defaultbib=false]{walpuski-article}
\usepackage{subcaption}

\newcommand{\AlphaTetrahedral}{\alpha_{\mathrm{T}}}
\newcommand{\BranchingLocus}[1]{\operatorname{Br}(#1)}
\newcommand{\AlphaTetrahedralSmoothed}{\tilde\alpha_{\mathrm{T}}}

\NewDocumentCommand{\Energy}{m m}{E\paren{#1;#2}}
\newcommand{\CAT}[1]{\operatorname{CAT}(#1)}
\newcommand{\RegularSet}[1]{\mathrm{Reg}\paren{#1}}
\newcommand{\SingularSet}[1]{\mathrm{Sing}\paren{#1}}

\newcommand{\ZeroSet}[1]{\mathrm{Z}\paren{#1}}

\newcommand{\Tripod}{Y}
\newcommand{\VertexSplitting}{j}
\newcommand{\FixedPointSet}[2]{\mathrm{Fix}_{#1}(#2)}
\newcommand{\CyclicGroup}[1]{\mathrm{Cyc}_{#1}}

\NewDocumentCommand{\Frequency}{m m m}{\scN_{#1}\paren{#2\IfBlankTF{#3}{}{,#3}}}
\newcommand{\qorq}{\quad\text{or}\quad}

\newcommand{\iu}{\mathrm{i}}

\title[
  plaintext={Smoothing Taubes–Wu's tetrahedral singularity model}
]{
  Smoothing Taubes--Wu's tetrahedral singularity model
}
\addauthor[
  inst={1},
  email={thomas.walpuski@hu-berlin.de},
  surname={Walpuski},
  onclick={https://walpu.ski/},
  orcid={0000-0002-2705-3423}
]{Thomas Walpuski}
\addaffiliation[
  department={Institut für Mathematik},
  city={Berlin},
  country={Germany},
  countrycode={DE}
]{Humboldt-Universität zu Berlin}
\license{CC-BY-NC-SA-4.0}

\date{2026-12-22}

\begin{document}
\maketitle

\begin{abstract}
  This article constructs a smoothing of Taubes--Wu's tetrahedral singularity model for harmonic $\ZModTwoZ$ $1$--forms in dimension three.
  The construction proceeds by vertex splitting harmonic maps into $\R$--trees and derives non-degeneracy using the recent work of Li--Parise--Zhang.
  The branching locus of the smoothing consists of two real analytic curves asymptotic to the branching locus of the tetrahedral singularity model.
\end{abstract}

\section{Introduction}
\label{Sec_Introduction}

There are numerous examples of singular harmonic $\ZModTwoZ$ $1$--forms \cites{Chen2025:PruningZ2ZHarmonic1Forms,ChenHeYan2026,ChenHe2026}.
Here singular means not non-degenerate in the sense of \citet{Donaldson2021},
that is,
either their branching loci fail to be smooth or
they do not vanish precisely to order $\sfrac12$ along the branching locus.
It is an interesting and difficult question whether every harmonic $\ZModTwoZ$ $1$--form arises as a limit of non-degenerate harmonic $\ZModTwoZ$ $1$--forms, possibly with respect to slightly perturbed metrics.

To leading order,
harmonic $\ZModTwoZ$ $1$--forms are modelled on their tangent cones;
see \cite[Theorem 2.6]{LiPariseZhang2026}.
The latter are harmonic $\ZModTwoZ$ $1$--forms $\alpha$ on $\R^d$ which are \defined{homogeneous},
that is, there is a $\mu > 0$ such that, for every $R > 0$,
\begin{equation*}
  R^*\alpha = R^\mu \alpha.
\end{equation*}
Here $R \co \R^d \to \R^d$ denotes multiplication by $R > 0$.
Here is a version of the problem posed above.
Does every homogeneous harmonic $\ZModTwoZ$ $1$--form $\alpha$ on $\R^d$ admit a \defined{smoothing},
that is,
a non-degenerate harmonic $\ZModTwoZ$ $1$--form $\tilde\alpha$ which is \defined{asymptotic} to $\alpha$ in the sense that $\paren{R^{-\mu} R^*\tilde\alpha}^{\otimes 2}$ converges locally uniformly to $\alpha^{\otimes 2}$ as $R$ tends to $\infty$?

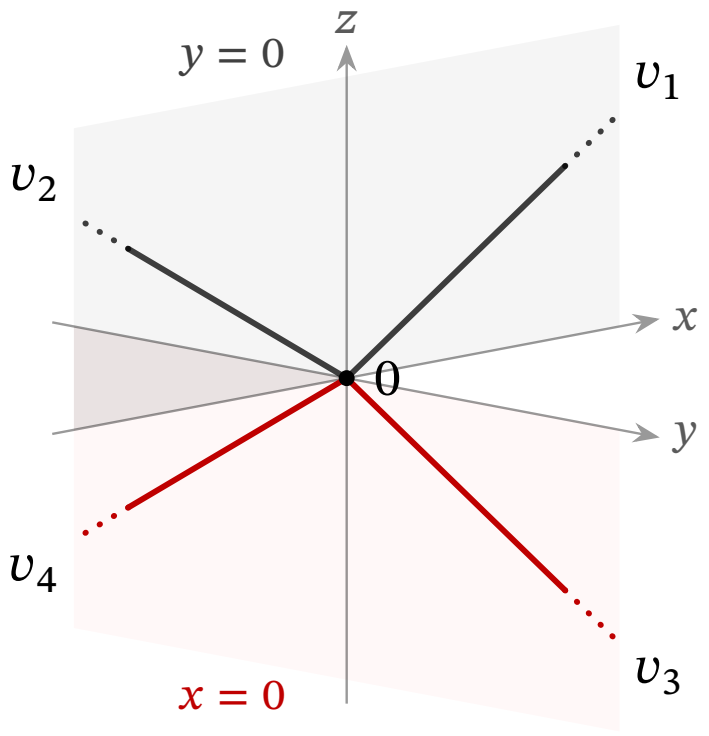
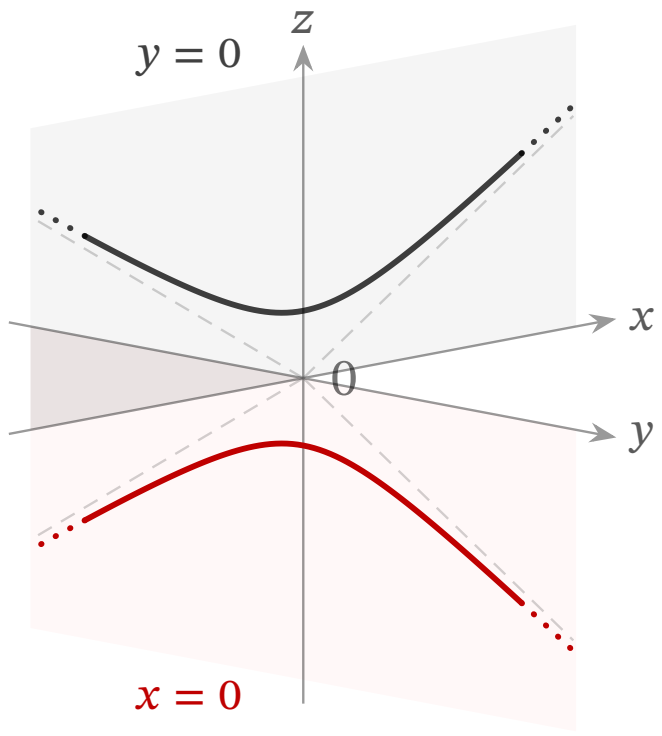
\begin{figure}[ht]
  \centering
  \begin{subfigure}[t]{.48\textwidth}
    \centering
\begingroup
\small
\begin{tikzpicture}[
  x={(.95cm,.18cm)}, y={(.95cm,-.18cm)}, z={(0cm,1.05cm)},
  >=Stealth,
  upper branch/.style={draw=black, draw opacity=.75, line width=1.1pt, line cap=round, line join=round},
  lower branch/.style={draw=red!75!black, line width=1.1pt, line cap=round, line join=round},
  continuation/.style={dash pattern=on 0pt off 3pt},
  reference/.style={draw=black, draw opacity=.18, line width=.45pt, densely dashed},
  coordinate axis/.style={->, draw=black, line width=.45pt},
  axis label/.style={font=\scriptsize, text=black, text opacity=.65, inner sep=2pt},
  ray label/.style={inner sep=3pt},
  plane label/.style={font=\scriptsize, inner sep=2pt}
]
  \fill[red, fill opacity=.03] (0,-1.9,0) -- (0,1.9,0)
    -- (0,1.9,-1.9) -- (0,-1.9,-1.9) -- cycle;
  \fill[black, fill opacity=.04] (-1.9,0,0) -- (1.9,0,0)
    -- (1.9,0,1.9) -- (-1.9,0,1.9) -- cycle;
  \begin{scope}
    \clip (0,-1.9,0) -- (0,1.9,0)
      -- (0,1.9,-1.9) -- (0,-1.9,-1.9) -- cycle;
    \fill[black, fill opacity=.05]
      (-1.9,0,0) -- (1.9,0,0)
      -- (1.9,0,1.9) -- (-1.9,0,1.9) -- cycle;
  \end{scope}
  \begin{scope}[transparency group, opacity=.40]
    \draw[coordinate axis] (-2.05,0,0) -- (2.18,0,0) coordinate (x-tip);
    \draw[coordinate axis] (0,-2.05,0) -- (0,2.18,0) coordinate (y-tip);
    \draw[coordinate axis] (0,0,-2.05) -- (0,0,2.1) coordinate (z-tip);
  \end{scope}
  \node[axis label, right] at (x-tip) {$x$};
  \node[axis label, right] at (y-tip) {$y$};
  \node[axis label, above] at (z-tip) {$z$};

  \foreach \sign in {-1,1} {
    \draw[upper branch] (0,0,0) -- ({\sign*1.52},0,1.075);
    \draw[upper branch, continuation]
      ({\sign*1.52},0,1.075) -- ({\sign*1.88},0,1.3294);
    \draw[lower branch] (0,0,0) -- (0,{\sign*1.52},-1.075);
    \draw[lower branch, continuation]
      (0,{\sign*1.52},-1.075) -- (0,{\sign*1.88},-1.3294);
  }
  \fill[black] (0,0,0) circle[radius=1.5pt];
  \node[right, inner sep=5pt] at (0,0,0) {$0$};
  \node[ray label, above right] at (1.88,0,1.3294) {$v_1$};
  \node[ray label, above left] at (-1.88,0,1.3294) {$v_2$};
  \node[ray label, below right] at (0,1.88,-1.3294) {$v_3$};
  \node[ray label, below left] at (0,-1.88,-1.3294) {$v_4$};
  \node[plane label, text=black, text opacity=.75, above=2pt]
    at (-.8,0,1.9) {$y=0$};
  \node[plane label, text=red!75!black, below=2pt]
    at (0,-.8,-1.9) {$x=0$};
\end{tikzpicture}
\endgroup
    \caption{$\BranchingLocus{\AlphaTetrahedral}$.}
    \label{Fig_TetrahedralBranchingLocus}
  \end{subfigure}\hfill
  \begin{subfigure}[t]{.48\textwidth}
    \centering
\begingroup
\small
\begin{tikzpicture}[
  x={(.95cm,.18cm)}, y={(.95cm,-.18cm)}, z={(0cm,1.05cm)},
  >=Stealth,
  upper branch/.style={draw=black, draw opacity=.75, line width=1.1pt, line cap=round, line join=round},
  lower branch/.style={draw=red!75!black, line width=1.1pt, line cap=round, line join=round},
  continuation/.style={dash pattern=on 0pt off 3pt},
  reference/.style={draw=black, draw opacity=.18, line width=.45pt, densely dashed},
  coordinate axis/.style={->, draw=black, line width=.45pt},
  axis label/.style={font=\scriptsize, text=black, text opacity=.65, inner sep=2pt},
  ray label/.style={inner sep=3pt},
  plane label/.style={font=\scriptsize, inner sep=2pt}
]
  \fill[red, fill opacity=.03] (0,-1.9,0) -- (0,1.9,0)
    -- (0,1.9,-1.9) -- (0,-1.9,-1.9) -- cycle;
  \fill[black, fill opacity=.04] (-1.9,0,0) -- (1.9,0,0)
    -- (1.9,0,1.9) -- (-1.9,0,1.9) -- cycle;
  \begin{scope}
    \clip (0,-1.9,0) -- (0,1.9,0)
      -- (0,1.9,-1.9) -- (0,-1.9,-1.9) -- cycle;
    \fill[black, fill opacity=.05]
      (-1.9,0,0) -- (1.9,0,0)
      -- (1.9,0,1.9) -- (-1.9,0,1.9) -- cycle;
  \end{scope}
  \begin{scope}[transparency group, opacity=.40]
    \draw[coordinate axis] (-2.05,0,0) -- (2.18,0,0) coordinate (x-tip);
    \draw[coordinate axis] (0,-2.05,0) -- (0,2.18,0) coordinate (y-tip);
    \draw[coordinate axis] (0,0,-2.05) -- (0,0,2.1) coordinate (z-tip);
  \end{scope}
  \node[axis label, right] at (x-tip) {$x$};
  \node[axis label, right] at (y-tip) {$y$};
  \node[axis label, above] at (z-tip) {$z$};

  \node[text=black, text opacity=.55, right, inner sep=5pt] at (0,0,0) {$0$};
  \foreach \sign in {-1,1} {
    \draw[reference] (0,0,0) -- ({\sign*1.88},0,1.3294);
    \draw[reference] (0,0,0) -- (0,{\sign*1.88},-1.3294);
  }
  \draw[upper branch, domain=-1.52:1.52, samples=81, variable=\t]
    plot ({\t},0,{sqrt(\t*\t/2+.18)});
  \draw[lower branch, domain=-1.52:1.52, samples=81, variable=\t]
    plot (0,{\t},{-sqrt(\t*\t/2+.18)});
  \foreach \sign in {-1,1} {
    \draw[upper branch, continuation, domain=1.52:1.88, samples=21, variable=\t]
      plot ({\sign*\t},0,{sqrt(\t*\t/2+.18)});
    \draw[lower branch, continuation, domain=1.52:1.88, samples=21, variable=\t]
      plot (0,{\sign*\t},{-sqrt(\t*\t/2+.18)});
  }
  \node[plane label, text=black, text opacity=.75, above=2pt]
    at (-.8,0,1.9) {$y=0$};
  \node[plane label, text=red!75!black, below=2pt]
    at (0,-.8,-1.9) {$x=0$};
\end{tikzpicture}
\endgroup
    \caption{$\BranchingLocus{\AlphaTetrahedralSmoothed}$.}
    \label{Fig_TetrahedralSmoothedBranchingLocus}
  \end{subfigure}
  \caption{Branching loci before and after smoothing.}
  \label{Fig_TetrahedralBranchingLoci}
\end{figure}

A particularly interesting example of such a singularity model is the tetrahedral model $\AlphaTetrahedral \in \Omega^1\paren{\R^3\setminus\BranchingLocus{\fl},\fl}$ constructed by \citet{TaubesWu2020:Z2ZEigenfunctionsExamples3D}.
Here the branching locus consists of four rays from the origin through the vertices of a regular tetrahedron;
see \autoref{Fig_TetrahedralBranchingLoci}.
The following result produces a smoothing of $\AlphaTetrahedral$.

\begin{theorem}
  \label{Thm_Tetrahedral}
  There is a non-degenerate harmonic $\ZModTwoZ$ $1$--form $\AlphaTetrahedralSmoothed \in \Omega^1\paren{\R^3\setminus \BranchingLocus{\AlphaTetrahedralSmoothed},\fl_\rT}$ which has non-empty branching locus and is asymptotic to $\AlphaTetrahedral$.
\end{theorem}

Here is a very rough sketch of the proof of \autoref{Thm_Tetrahedral}.
The harmonic $\ZModTwoZ$ $1$--form $\AlphaTetrahedral$ arises from a harmonic map $f_0$ from $\R^3$ into a $4$--pod $T_0$,
a tree with four rays emanating from a central vertex.
Vertex splitting produces a trivalent tree $T$ with the same ends as $T_0$ and the existence theory for harmonic maps into $\R$--trees produces a harmonic map $f \co \R^3 \to T$ asymptotic to $f_0$.
Growth considerations show that the frequencies of $\AlphaTetrahedralSmoothed$ are strictly less than $1$.
By symmetry,
the branching locus of $\AlphaTetrahedralSmoothed$ is locally planar.
This forces frequency $\tfrac12$ at branch points and, therefore, non-degeneracy by \cite[Theorem 1]{LiPariseZhang2026}.

The method underlying the proof of \autoref{Thm_Tetrahedral} might be useful to construct (partial) smoothings of other singularity models.
The proof of non-degeneracy of $\AlphaTetrahedralSmoothed$, however, heavily leans on sublinear growth.
It may instead be possible to use ideas from the regularity theory for the thin obstacle problem,
e.g., the use of monotonicity in tangential directions in \cite[Lemma~2.1(c)]{FernandezRealTorresLatorre2023:GenericThinObstacle}.

\paragraph{Acknowledgements}
The author thanks the organisers and speakers of the Clay Research Conference workshop \enquote{Multi-valued Harmonicity},
which inspired this article.

\paragraph{AI Declaration}
AI (in the form of GPT-6 Astra) has been used extensively in the preparation of this article to
develop an initial construction of $\AlphaTetrahedralSmoothed$ using the thin obstacle problem,
reorganise it via harmonic maps into $\R$--trees,
prepare illustrations,
review the literature, and
proofread the manuscript.
The present article was written by the author,
who takes full responsibility for its content.

\paragraph{Conventions}
Throughout this article,
$d \in \set{2,3,\ldots}$.

\section{Harmonic maps into \texorpdfstring{$\R$}{R}--trees and harmonic \texorpdfstring{$\ZModTwoZ$ $1$}{Z/2Z 1}--forms}
\label{Sec_HarmonicMapsIntoRTrees}

Here is a very brief recollection of the relation between harmonic maps into $\R$--trees and harmonic $\ZModTwoZ$ $1$--forms.
Readers familiar with the more comprehensive discussion in \cite[§5]{HeWentworthZhang2024} may skip ahead.

An \defined{$\R$--tree} is a non-empty metric space $T$ in which,
for every $x,y\in T$,
there is a unique arc joining $x$ to $y$, denoted by $[x,y]$ and isometric to $[0,d(x,y)] \subseteq \R$;
see \cites[§2.1]{HeWentworthZhang2024}[Definition~2.1]{Hughes2004:TreesUltrametricSpaces}.
\citet{KorevaarSchoen1993} have developed a theory of harmonic maps from Riemannian manifolds into complete metric spaces, e.g., complete $\R$--trees.
For every Riemannian manifold $(X,g)$ and complete metric space $T$,
there is a Sobolev space $W_\loc^{1,2}(X,T)$.
For every $f \in W_\loc^{1,2}(X,T)$,
there is a non-negative $\abs{\rd f} \in L_\loc^2(X)$;
moreover, the \defined{energy} of $f$ on an open subset $U \subseteq X$ with compact closure is
\begin{equation*}
  \Energy{f}{U} = \int_U \abs{\rd f}^2 \, \vol_g.
\end{equation*}
This agrees with the usual Dirichlet energy if $T = \R$.
A map $f\in W_\loc^{1,2}(X,T)$ is \defined{harmonic} if it is locally energy-minimising,
that is,
for every open subset $U \subseteq X$
with compact closure and smooth boundary and
for every $\phi \in W_\loc^{1,2}(X,T)$ with $\phi|_{\del U} = f|_{\del U}$,
\begin{equation*}
  \Energy{f}{U}\leq\Energy{\phi}{U}.
\end{equation*}
Since $\R$--trees are $\CAT{0}$ spaces \cite[Chapter II Example 1.15(5)]{Bridson1999},
existence and uniqueness for the Dirichlet problem hold \cite[Theorem~2.2]{KorevaarSchoen1993}.

Let $T$ be a complete $\R$--tree and $f \co X \to T$ a non-constant harmonic map.
A point $x \in X$ is \defined{regular} if there is a neighbourhood $x \in U \subseteq X$ such that $f(U)$ is contained in a geodesic segment of $T$.
On such a neighbourhood,
$f$ admits an $\R$--valued harmonic lift $f_U$, unique up to an isometry of $\R$;
in particular,
$\rd f_U \in \Omega^1(U)$ is determined by $f$ up to sign.
Denote the regular locus by $\RegularSet{f}$ and its complement by $\SingularSet{f}$.
By \cite[(argument in the proof of) Theorem~5.15]{HeWentworthZhang2024},
the $\rd f_U$ assemble into a harmonic $\ZModTwoZ$ $1$--form
\begin{equation*}
  \alpha_f \in \Omega^1(X \setminus \BranchingLocus{\alpha_f},\fl_f)
  \quad
  \text{satisfying}
  \quad
  \abs{\alpha_f} = \abs{\rd f}
\end{equation*}
and with branching locus
\begin{equation}
  \label{Eq_BranchingWithinSingular}
  \BranchingLocus{\alpha_f} \subseteq \SingularSet{f}.
\end{equation}
The reader should beware that not every harmonic $\ZModTwoZ$ $1$--form arises from this construction,
even if $X$ is simply connected;
see \cite[Example~7.2]{HeWentworthZhang2024}.

\section{Spectral equipartitions and harmonic maps into \texorpdfstring{$\R$}{R}--trees}
\label{Sec_SpectralEquipartitions}

This section describes a method,
essentially due to \citet{WangZhang2010:CompetingSystems},
for constructing homogeneous harmonic maps from $\R^d$ into $k$--pods
and, therefore,
homogeneous harmonic $\ZModTwoZ$ $1$--forms.

\begin{definition}
  \label{Def_Partition}
  The following definitions are adapted from \cites[§2]{BerardHelffer2014:SpectralEquipartitions}[Theorem~3.4]{HelfferHoffmannOstenhofTerracini2009:SpectralPartitions}:
  \begin{enumerate}
  \item 
    A \defined{partition} of $S^{d-1}$ is a finite set $\sD$ of pairwise disjoint, connected, open subsets of $S^{d-1}$ satisfying
    \begin{equation*}
      S^{d-1} = \bigcup_{D \in \sD} \bar D.
    \end{equation*}
  \item
    A \defined{spectral equipartition} is a partition $\sD$ of $S^{d-1}$ such that
    $\lambda_1(D)$,
    the \nth{1} eigenvalue of $\Delta$ on $D$ with Dirichlet boundary conditions,
    is independent of $D \in \sD$.
  \item
    A \defined{balanced ground state} of a spectral equipartition $\sD$ of $S^{d-1}$ with joint \nth{1} eigenvalue $\lambda$ is a $\sD$--tuple of non-negative $\lambda$--eigenfunctions $\paren[\big]{\phi_D \in W_0^{1,2}\paren{D}}_{D \in \sD}$ such that,
    for every $D \in \sD$,
    \begin{equation}
      \label{Eq_BalancingCondition}
      (\Delta - \lambda) \paren*{\phi_D - \sum_{E \in \sD \setminus\set{D}} \phi_E } \geq 0
    \end{equation}
    in the sense of distributions.
    Here the extension by zero $W_0^{1,2}\paren{D} \incl W^{1,2}\paren{S^{d-1}}$ is suppressed from the notation.
  \end{enumerate}
\end{definition}

Here is a straightforward method to construct spectral equipartitions admitting a balanced ground state.

\begin{example}
  \label{Exa_ConvexRegularPolytopes=>BalancedEquispectraPartition}
  Every regular convex polytope $P \subseteq \R^d$ centred at $0$ determines a spectral equipartition $\sD_P$.
  For every facet $F$ of $P$,
  denote by $D_F \in \sD_P$ the radial projection of the relative interior of $F$ to $S^{d-1}$.
  The isometry group $\Isom(P) \leq \rO(d)$ acts transitively on $\sD_P$.
  The normalised ground state $(\phi_D)_{D \in \sD_P}$,
  determined by
  \begin{equation*}
    \int_D \phi_D^2 = 1,
  \end{equation*}
  is balanced.
  Indeed,
  if $D,E \in \sD_P$ are adjacent,
  then there is a reflection $\rho \in \Isom(P)$ with $\rho(D) = E$ and $\phi_D = \phi_E \circ \rho$.
  Therefore,
  by odd reflection and Kato's inequality for the Laplacian applied to $\phi_D+\phi_E = \abs{\phi_D-\phi_E}$,
  \begin{equation*}
    \paren{\Delta-\lambda}\paren{\phi_D-\phi_E} = 0 \qandq
    \paren{\Delta-\lambda}\paren{\phi_D+\phi_E} \leq 0
    \quad\text{on}\quad
    \paren{\bar D \cup \bar E}^\circ.
  \end{equation*}  
  The subset of $S^{d-1}$ not covered by open subsets of the form $D$ or $\paren{\bar D \cup \bar E}^\circ$ has Sobolev $2$--capacity zero.
  Therefore,
  \autoref{Eq_BalancingCondition} holds.
\end{example}

\begin{remark}
  \label{Rmk_MinimalSpectralPartitions}
  For every $k \geq 2$,
  there is a \defined{minimal spectral $k$--partition} of $S^{d-1}$,
  a partition $\sD$ of $S^{d-1}$ that minimises the energy
  \begin{equation*}
    \Lambda(\sD) \coloneq \max_{D \in \sD} \lambda_1(D)
  \end{equation*}
  among all partitions of cardinality $k$ \cite[Theorem~3.1 and §5]{ContiTerraciniVerzini2005:SpectralPartitions}.
  Every such partition admits a balanced ground state
  \cites[Theorem~3.4]{HelfferHoffmannOstenhofTerracini2009:SpectralPartitions}[Proof of Theorem~3.1]{HelfferHoffmannOstenhofTerracini2010:Dimension3}.
  Interested readers may consult the surveys
  \cites{BonnaillieNoelHelffer2017:SpectralPartitionsSurvey}{OgnibeneVelichkov2026:OptimalPartitionSurvey}.
\end{remark}

\begin{prop}
  \label{Prop_BalancedEquispectralPartition=>HarmonicMapIntoTree}
  Let $\sD$ be a spectral equipartition of $S^{d-1}$ with joint \nth{1} eigenvalue $\lambda > 0$.
  Define $\mu > 0$ by $\mu(\mu+d-2) = \lambda$ and consider the $\R$--tree
  \begin{equation*}
    T = T_\sD
    \coloneq
    \set[\big]{
      x \in [0,\infty)^{\sD}
      :
      \text{for every}~ D,D' \in \sD,
      \text{if}~ x_D \cdot x_{D'} \neq 0,
      \text{then}~
      D = D' },
  \end{equation*}
  equipped with the intrinsic path metric.
  If $(\phi_D)_{D \in \sD}$ is a balanced ground state,
  then the map $f \co \R^d \to T$ defined by
  \begin{equation*}
    f(x)_D
    \coloneq
    \begin{cases}
      \abs{x}^\mu \phi_D\paren[\big]{\tfrac{x}{\abs{x}}} & \text{if}~ x \in (0,\infty) \cdot D, \\
      0 & \text{otherwise}
    \end{cases}
  \end{equation*}
  is harmonic.
\end{prop}

\begin{proof}
  For every $D \in \sD$,
  \begin{equation*}
    (\Delta_{S^{d-1}}-\lambda) \phi_D \leq 0
  \end{equation*}
  on $S^{d-1}$ in the sense of distributions.
  Together with \autoref{Eq_BalancingCondition}, this implies that
  the $D$--component $f_D \co \R^d \to [0,\infty)$ of $f \co \R^d \to T$ 
  satisfies
  \begin{equation}
    \label{Eq_FDInequalities}
    \Delta_{\R^d}f_D \leq 0
    \qandq
    \Delta_{\R^d} \paren*{f_D - \sum_{E \in \sD\setminus\set{D}} f_E} \geq 0
  \end{equation}
  on $\R^d \setminus \set{0}$ in the sense of distributions.
  Since $f_D \in W_\loc^{1,2}(\R^d)$ and $\set{0}$ has Sobolev $2$--capacity zero,
  \autoref{Eq_FDInequalities} holds on $\R^d$.
  Therefore,
  the assertion is a direct consequence of \cite[Theorem~1.6]{WangZhang2010:CompetingSystems}.
\end{proof}

\begin{remark}
  \label{Rmk_SpectralEquipartitionTaubesWu}
  For the spectral equipartition $\sD = \sD_P$ introduced in \autoref{Exa_ConvexRegularPolytopes=>BalancedEquispectraPartition},
  $\Isom(P) \leq \rO(d)$ acts isometrically on $T$ and $f \co \R^d \to T$ is $\Isom(P)$--equivariant.
  This is useful for the partial smoothing method discussed in \autoref{Sec_VertexSplitting}.
\end{remark}

\begin{example}
  \label{Exa_1400}
  Here are some concrete applications of \autoref{Sec_HarmonicMapsIntoRTrees} and \autoref{Prop_BalancedEquispectralPartition=>HarmonicMapIntoTree} to \autoref{Exa_ConvexRegularPolytopes=>BalancedEquispectraPartition}:
  \begin{enumerate}
  \item
    \label{Exa_1400_SquareRootModel}
    For a regular $k$--gon $P \subseteq \C$,
    the resulting harmonic $\ZModTwoZ$ $1$--form on $\C$ is $\Re(c z^{k/2-1} \rd z)$ for some $c \in \C^\times$ depending on $P$ and the choice of balanced ground state.
  \item
    \label{Exa_1400_Tetrahedral}
    \citet[Section~2.2]{FranceschiniMazzeoMinter2026:StratifiedBranching} observe that if $P \subseteq \R^3$ is a regular tetrahedron,
    then the resulting harmonic $\ZModTwoZ$ $1$--form $\AlphaTetrahedral$ agrees with the one constructed in \cite[Proposition 2.2]{TaubesWu2020:Z2ZEigenfunctionsExamples3D} up to scaling and rotation.    
  \item
    \label{Exa_1400_Octahedral}
    The cross-polytope $P \subseteq \R^d$ with vertices $\pm e_1,\ldots,\pm e_d$ induces an \emph{ordinary} harmonic form, namely, up to a constant, $\rd (x_1\cdots x_d)$.
  \end{enumerate}
\end{example}

\begin{remark}
  \label{Rmk_PolytopeZeroSet}
  In the situation of \autoref{Prop_BalancedEquispectralPartition=>HarmonicMapIntoTree} applied to \autoref{Exa_ConvexRegularPolytopes=>BalancedEquispectraPartition} with $d \geq 3$,
  \begin{equation*}
    \ZeroSet{\alpha_f}=[0,\infty)\cdot P^{(d-3)}
  \end{equation*}
  with $P^{(d-3)}$ denoting the $(d-3)$--skeleton of $P$.
  Indeed, in the cone over each $D\in\sD_P$,
  the radial derivative of $r^\mu\phi_D$ is positive.
  Along the relative interior of an interface between two such cones,
  $\alpha_f$ is conormal and non-zero by Hopf's boundary point lemma \cite[Lemma~3.4]{Gilbarg2001}.
  Wherever two interfaces with distinct conormals meet,
  $\alpha_f$ vanishes by continuity.
  A simple monodromy consideration shows that
  $\BranchingLocus{\alpha_f} = \ZeroSet{\alpha_f}$
  if an odd number of facets meet along each $(d-3)$--face of $P$ and
  $\BranchingLocus{\alpha_f} = \emptyset$ otherwise.
\end{remark}

\section{Vertex splitting harmonic maps into \texorpdfstring{$\R$}{R}--trees}
\label{Sec_VertexSplitting}

Let $f_0 \co X \to T_0$ be a harmonic map into an $\R$--tree and $\alpha_0$ the resulting harmonic $\ZModTwoZ$ $1$--form.
The local model for non-degenerate harmonic $\ZModTwoZ$ $1$--forms arises from a harmonic map into a tripod $\Tripod$;
see \autoref{Exa_1400}~\autoref{Exa_1400_SquareRootModel}.
This suggests the \emph{naive} idea that $\alpha_0$ might be desingularised by modifying $f_0$ into a harmonic map $f \co X \to T$ with values in a $3$--valent $\R$--tree obtained from $T_0$ via vertex splitting \cite[§2.3]{BondyMurty2008:GraphTheory}.
The following result provides a method for implementing such modifications if $X = \R^d$ and assuming a certain amount of symmetry.

\begin{prop}
  \label{Prop_TreeModification}
  Let
  $G \leq \Orthogonal(d)$ be a finite reflection group and $Q \subseteq \R^d$ a closed fundamental chamber,
  $T_0$, $T$ complete, locally compact $\R$--trees equipped with isometric $G$--actions,
  $\VertexSplitting \co T_0 \to T$ a $G$--equivariant $1$--Lipschitz map, and
  $S_0 \subseteq T_0$ a closed subtree such that $\VertexSplitting|_{S_0}$ is an isometry onto $S \coloneq \VertexSplitting(S_0) \subseteq T$.
  For every facet $F \subseteq Q$,
  denote by $\sigma_F$ the reflection in its supporting hyperplane and set
  \begin{equation*}
    I_0^F \coloneq S_0 \cap \FixedPointSet{\sigma_F}{T_0}
    \qandq
    I^F \coloneq S \cap \FixedPointSet{\sigma_F}{T}.
  \end{equation*}
  Suppose that there is a constant $c \geq 0$ such that,
  for every facet $F \subseteq Q$,
  \begin{equation*}
    I^F \subseteq \bar B_c(\VertexSplitting(I_0^F)).
  \end{equation*}
  If $f_0 \co \R^d \to T_0$ is a $G$--equivariant harmonic map with $f_0(Q) \subseteq S_0$,
  then there is a $G$--equivariant harmonic map $f \co \R^d \to T$ with
  \begin{equation}
    \label{Eq_TreeModification_Distance}
    \sup_{x \in \R^d} d\paren{\VertexSplitting \circ f_0(x),f(x)} \leq c;
  \end{equation}
  moreover, it satisfies
  \begin{equation}
    \label{Eq_TreeModification_Containment}
    f(Q) \subseteq S.
  \end{equation}  
\end{prop}

The following example might make the above more palatable.

\begin{figure}[h]
  \centering
\begingroup
\small
\begin{tikzpicture}[
  x=1cm, y=1cm,
  >=Stealth,
  tree/.style={draw=black, draw opacity=.75, line width=.9pt, line cap=round, line join=round},
  distinguished/.style={draw=red!75!black, line width=1.5pt, line cap=round, line join=round},
  exchange/.style={<->, draw=black, line width=rule_thickness},
  continuation/.style={dash pattern=on 0pt off 3pt},
  ray label/.style={inner sep=3pt},
  vertex/.style={circle, fill=black, inner sep=1.5pt}
]
  \draw[tree] (-.8,-1.25714) -- (0,0) -- (.8,1.25714);
  \draw[distinguished] (-.8,1.25714) -- (0,0) -- (.8,-1.25714);
  \draw[tree, continuation] (-.8,-1.25714) -- (-1.05,-1.65);
  \draw[tree, continuation] (.8,1.25714) -- (1.05,1.65);
  \draw[distinguished, continuation] (-.8,1.25714) -- (-1.05,1.65);
  \draw[distinguished, continuation] (.8,-1.25714) -- (1.05,-1.65);
  \node[vertex, label=right:{$o$}] at (0,0) {};
  \node[ray label, above left] at (-1.05,1.65) {$R_4$};
  \node[ray label, above right] at (1.05,1.65) {$R_3$};
  \node[ray label, below left] at (-1.05,-1.65) {$R_1$};
  \node[ray label, below right] at (1.05,-1.65) {$R_2$};
  \begin{scope}[transparency group, opacity=.55]
    \draw[exchange] (-.65,1.4) to[bend left=22]
      node[above] {$\rho_y$} (.65,1.4);
    \draw[exchange] (-.65,-1.4) to[bend right=22]
      node[below] {$\rho_x$} (.65,-1.4);
  \end{scope}
  \node at (0,-2.35) {$T_0 \supseteq {\color{red!75!black}S_0}$};

  \draw[->, line width=rule_thickness] (1.85,0) -- node[above] {$\VertexSplitting$} (3.15,0);

  \begin{scope}[xshift=5cm]
    \draw[tree] (-.8,-1.41190) -- (0,-.65) -- (0,.65) -- (.8,1.41190);
    \draw[distinguished] (-.8,1.41190) -- (0,.65) -- (0,-.65) -- (.8,-1.41190);
    \draw[tree, continuation] (-.8,-1.41190) -- (-1.05,-1.65);
    \draw[tree, continuation] (.8,1.41190) -- (1.05,1.65);
    \draw[distinguished, continuation] (-.8,1.41190) -- (-1.05,1.65);
    \draw[distinguished, continuation] (.8,-1.41190) -- (1.05,-1.65);
    \node[vertex] at (0,.65) {};
    \node[vertex] at (0,-.65) {};
    \node[right, inner sep=5pt] at (0,.65) {$\VertexSplitting(e_{D_4})$};
    \node[right, inner sep=5pt] at (0,-.65) {$\VertexSplitting(e_{D_2})$};
    \fill[black] (0,0) circle[radius=1pt];
    \node[left, inner sep=5pt] at (0,0) {$\VertexSplitting(o)$};
    \node[ray label, above left] at (-1.05,1.65) {$\VertexSplitting(R_4)$};
    \node[ray label, above right] at (1.05,1.65) {$\VertexSplitting(R_3)$};
    \node[ray label, below left] at (-1.05,-1.65) {$\VertexSplitting(R_1)$};
    \node[ray label, below right] at (1.05,-1.65) {$\VertexSplitting(R_2)$};
    \begin{scope}[transparency group, opacity=.55]
      \draw[exchange] (-.65,1.4) to[bend left=22]
        node[above] {$\rho_y$} (.65,1.4);
      \draw[exchange] (-.65,-1.4) to[bend right=22]
        node[below] {$\rho_x$} (.65,-1.4);
    \end{scope}
    \node at (0,-2.35) {$T \supseteq {\color{red!75!black}S}$};
  \end{scope}
\end{tikzpicture}
\endgroup
  \caption{The vertex splitting in \autoref{Exa_TetrahedralInputForTreeModification}.}
  \label{Fig_TetrahedralVertexSplitting}
\end{figure}
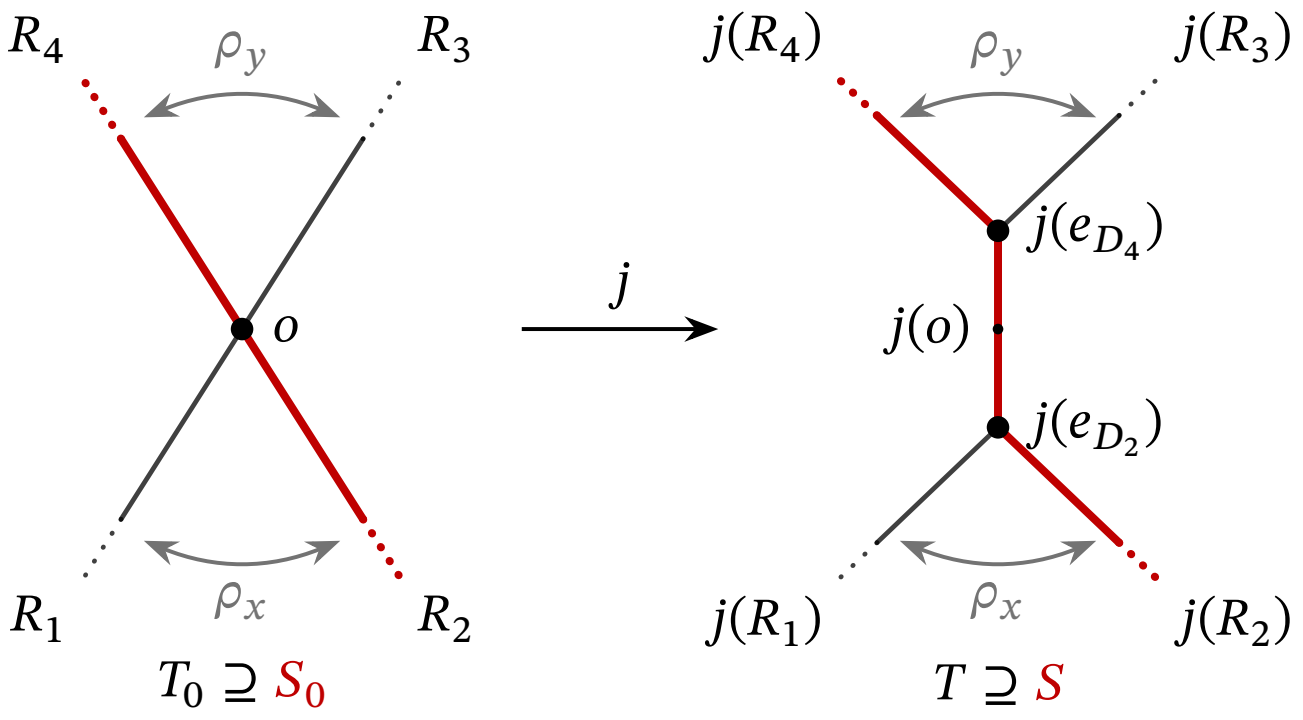

\begin{example}
  \label{Exa_TetrahedralInputForTreeModification}
  Consider the situation of \autoref{Exa_1400}~\autoref{Exa_1400_Tetrahedral} with the regular tetrahedron $P \subseteq \R^3$ spanned by
  \begin{equation*}
    v_1 \coloneq \paren{\sqrt{2},0,1}, \quad
    v_2 \coloneq \paren{-\sqrt{2},0,1}, \quad
    v_3 \coloneq \paren{0,\sqrt{2},-1}, \qandq
    v_4 \coloneq \paren{0,-\sqrt{2},-1}.
  \end{equation*}
  Denote by $D_i \in \sD$ the radial projection of the relative interior of the facet opposite to the vertex $v_i \in P$ ($i=1,2,3,4$).
  The $\R$--tree $T_0 \coloneq T_\sD$ consists of four rays $R_i \coloneq [0,\infty) \cdot e_{D_i}$ ($i=1,\ldots,4$) joined at the vertex $o \coloneq (0,0,0,0) \in T_0$.
  Denote by $\rho_x$ and $\rho_y$ the reflections in the planes $x=0$ and $y=0$, respectively, and set
  \begin{equation*}
    G \coloneq \Span{\rho_x,\rho_y} \leq \Isom(P).
  \end{equation*}
  With respect to the obvious identification $\Isom(P) = S_4$,
  $G = \Span{(12),(34)} \iso \CyclicGroup{2}^2$.
  Evidently,
  \begin{equation*}
    Q \coloneq \set[\big]{ (x,y,z) \in \R^3 : x \geq 0, y \geq 0 }
  \end{equation*}
  is a closed fundamental chamber.  
  By direct inspection,
  the harmonic map $f_0 \co \R^3 \to T_0$ obtained from \autoref{Prop_BalancedEquispectralPartition=>HarmonicMapIntoTree} satisfies
  \begin{equation*}
    f_0(Q) \subseteq S_0 \coloneq R_2 \cup R_4.
  \end{equation*}

  The equivalence relation $\sim$ generated by
  \begin{equation*}
    te_{D_1} \sim te_{D_2}
    \qandq
    te_{D_3} \sim te_{D_4}
    \qforeveryq
    t \in [0,1]
  \end{equation*}
  is $G$--invariant.
  Therefore,
  $T \coloneq T_0/\sim$
  equipped with the quotient path metric is a complete, locally compact $\R$--tree with an isometric $G$--action,
  and the quotient map $\VertexSplitting \co T_0 \to T$ is $G$--equivariant and $1$--Lipschitz.
  Evidently,
  $\VertexSplitting|_{S_0}$ is an isometry.
  The facets of $Q$ are $F_x \coloneq \set[\big]{ (0,y,z) \in Q }$ and $F_y \coloneq \set[\big]{ (x,0,z) \in Q }$. 
  By direct inspection,
  \begin{equation*}
    I_0^{F_x} = R_4, \quad
    I^{F_x} = \VertexSplitting\paren{R_4 \cup [0,1] \cdot e_{D_2}}, \quad
    I_0^{F_y} = R_2, \qandq
    I^{F_y} = \VertexSplitting\paren{R_2 \cup [0,1] \cdot e_{D_4}}.
  \end{equation*}
  This verifies the hypotheses of \autoref{Prop_TreeModification} with $c=1$.
  Denote by $f \co \R^3 \to T$ the harmonic map obtained from \autoref{Prop_TreeModification} and set
  \begin{equation*}
    \AlphaTetrahedralSmoothed \coloneq \alpha_f.
    \qedhere
  \end{equation*}
\end{example}

\begin{proof}[Proof of \autoref{Prop_TreeModification}]
  For every $R > 0$,
  by \cite[Theorem~2.2]{KorevaarSchoen1993},
  there is a unique energy-minimising map $f^{\leq R} \co B_R(0) \to T$ with
  \begin{equation*}
    f^{\leq R}|_{\del B_R(0)} = \VertexSplitting \circ f_0|_{\del B_R(0)}.
  \end{equation*}
  By uniqueness,
  $f^{\leq R}$ is $G$--equivariant.
  The next three steps construct $f$ as a locally uniform limit of the $f^{\leq R}$.

  \begin{step}
    \label{Step_1_Containment}
    $f^{\leq R}(Q \cap B_R(0)) \subseteq S$.
  \end{step}
     
  Denote by $\pr_S \co T \to S$ the nearest point projection onto $S$.
  If $R \subseteq T$ is a closed subtree with $R \cap S \neq \emptyset$,
  then $\pr_S(R) \subseteq R$.
  Indeed, if $x \in R$ and $y \in R \cap S$,
  then $\pr_S(x) \in [x,y] \subseteq R$.
  If $F \subseteq Q$ is a facet,
  then $\VertexSplitting \circ f_0(0) \in I^F = S \cap \FixedPointSet{\sigma_F}{T}$ and,
  therefore,
  \begin{equation*}
    \pr_S\paren{\FixedPointSet{\sigma_F}{T}} \subseteq \FixedPointSet{\sigma_F}{T}.
  \end{equation*}

  By the above,
  for every facet $F \subseteq Q$,
  \begin{equation*}
    \pr_S \circ f^{\leq R}(F \cap B_R(0))
    \subseteq
    I^F.
  \end{equation*}
  Therefore,
  $\pr_S \circ f^{\leq R}|_{Q \cap B_R(0)} \in W^{1,2}\paren{Q \cap B_R(0),T}$ admits a unique $G$--equivariant extension $g \in W^{1,2}\paren{B_R(0),T}$.
  Since $\VertexSplitting \circ f_0(Q) \subseteq S$ and $\pr_S$ is $1$--Lipschitz,
  \begin{equation*}   
    g|_{\del B_R(0)} = \VertexSplitting \circ f_0|_{\del B_R(0)}
    \qandq
    \Energy{g}{B_R(0)} \leq \Energy{f^{\leq R}}{B_R(0)}.
  \end{equation*}
  Therefore,
  $f^{\leq R} = g$;
  hence, the assertion holds.

  \begin{step}
    \label{Step_1_BoundOnFundamentalChamber}
    $\sup\limits_{x \in Q \cap B_R(0)} d\paren{\VertexSplitting \circ f_0(x),f^{\leq R}(x)} \leq c$.
  \end{step}

  The subset
  \begin{equation*}
    \sC \coloneq \set[\big]{ (x,y) \in S^2 : d(x,y) \leq c }
  \end{equation*}
  is closed and convex.
  Denote by $\pr_\sC \co S^2 \to\sC$ the nearest point projection.
  For every $x,y \in S$ and identifying $S \supseteq [x,y] = [0,\ell] \subseteq \R$ with $\ell \coloneq d(x,y)$,
  \begin{equation*}
    \pr_\sC(x,y) = \paren*{\tfrac12(\ell-c)^+,\ell-\tfrac12(\ell-c)^+}.
  \end{equation*}
  For every facet $F \subseteq Q$,
  \begin{equation*}
    \pr_\sC\paren{\VertexSplitting\paren{I_0^F} \times I^F}
    \subseteq
    \VertexSplitting\paren{I_0^F} \times I^F.
  \end{equation*}
  Indeed, if $x \in \VertexSplitting\paren{I_0^F}$ and $y \in I^F$,
  then there is an $m \in \VertexSplitting(I_0^F)$ such that $d(\VertexSplitting(I_0^F),y) = d(m,y) \leq c$.
  Since $d(x,m) = d(x,y) - d(m,y) \geq \ell - c$,
  $\pr_1 \circ \pr_\sC(x,y) \in \VertexSplitting\paren{I_0^F}$.
  Similarly,
  $\pr_2 \circ \pr_\sC(x,y) \in I^F$.

  Since $f^{\leq R} = \VertexSplitting \circ f_0$ on $\del B_R(0)$,
  $\paren{\VertexSplitting \circ f_0, f^{\leq R}}(Q \cap \del B_R(0)) \subseteq \sC$.
  As above,
  $\paren[\big]{(\VertexSplitting|_{S_0})^{-1},\one_{S}} \circ \pr_\sC \circ \paren{\VertexSplitting \circ f_0, f^{\leq R}}$
  admits a unique $G$--equivariant extension $(g_0,g) \in W^{1,2}\paren{B_R(0),T_0 \times T}$.
  By construction,
  \begin{equation*}
    g_0|_{\del B_R(0)} = f_0|_{\del B_R(0)}, \quad
    g|_{\del B_R(0)} = f^{\leq R}|_{\del B_R(0)},
  \end{equation*}
  and
  \begin{equation*}
    \Energy{g_0}{B_R(0)} + \Energy{g}{B_R(0)}
    \leq
    \Energy{f_0}{B_R(0)} + \Energy{f^{\leq R}}{B_R(0)}.
  \end{equation*}
  Therefore,
  $g_0 = f_0|_{B_R(0)}$ and $g = f^{\leq R}|_{B_R(0)}$;
  hence, the assertion holds.
  
  \begin{step}
    Construction of $f$.
  \end{step}

  By \autoref{Step_1_BoundOnFundamentalChamber} and $G$--equivariance,
  \begin{equation*}
    \sup_{x \in B_R(0)} d\paren{\VertexSplitting \circ f_0(x), f^{\leq R}(x)} \leq c.
  \end{equation*}
  Therefore,
  by \cite[Theorem~1.4]{ZhangZhongZhu2019:QuantitativeGradientEstimates},
  for every $r > 0$ and $R \gg_r 1$,
  \begin{equation*}
    \Lip\paren{f^{\leq R}|_{B_r(0)}} \lesssim_{c,d,r,f_0} 1.
  \end{equation*}
  Since $T$ is complete and locally compact,
  by Arzelà--Ascoli,
  there is a sequence $(R_n)$ converging to $\infty$ such that $(f^{\leq R_n})$ converges locally uniformly to a locally Lipschitz map $f \co \R^d \to T$.
  By the argument in the proof of \cite[Theorem~2.7.1]{KorevaarSchoen1993},
  $f$ is harmonic.
  By construction, $f$ is $G$--equivariant and satisfies \autoref{Eq_TreeModification_Distance} and \autoref{Eq_TreeModification_Containment}.
\end{proof}

\begin{remark}
  \label{Rmk_VertexSplittingObstacleProblem}
  The restriction $f|_Q \co Q \to S$ of the harmonic map obtained from \autoref{Prop_TreeModification} locally minimises the energy in
  \begin{equation*}
    \set[\big]{
      g \in W_\loc^{1,2}\paren{Q,S}
      :
      g(F) \subseteq I^F ~\text{for every facet}~ F \subseteq Q
    }.
  \end{equation*}
  This is a kind of thin obstacle problem.
  Indeed,
  if $S$ is isometric to an interval in $\R$ and identified with it,
  then $u \coloneq f|_Q \co Q \to \R$ solves a (classical) thin obstacle problem;
  see \cite{FernandezReal2022:ThinObstacleSurvey} for a survey.
\end{remark}

The following observation verifies the expected asymptotics of the harmonic $\ZModTwoZ$ $1$--form associated with $f$.

\begin{prop}
  \label{Prop_VertexSplittingAsymptotics}
  In the situation of \autoref{Prop_TreeModification},
  suppose that
  $T_0$ is obtained by attaching finitely many rays to a vertex $o$,
  $f_0$ is homogeneous of degree $\mu>0$, and
  $S_0$ is isometric to an interval in $\R$.
  If $f\co\R^d\to T$ is a $G$--equivariant harmonic map satisfying \autoref{Eq_TreeModification_Distance} and \autoref{Eq_TreeModification_Containment},
  then
  $\alpha_f$ is asymptotic to $\alpha_{f_0}$.
  Moreover,  
  if $\BranchingLocus{\alpha_{f_0}} \neq \emptyset$,
  then $\BranchingLocus{\alpha_f} \neq \emptyset$.
\end{prop}

\begin{proof}
  On the open dense subset $U \coloneq G \cdot Q^\circ \subseteq \R^d$,
  $\alpha_{f} = \rd f$ and $\alpha_{f_0} = \rd f_0$ are ordinary harmonic $1$--forms.
  By \autoref{Eq_TreeModification_Distance} and interior estimates,
  $R^{-\mu}R^*\alpha_f$ locally smoothly converges to $\alpha_{f_0}$ on $U$ as $R$ tends to $\infty$.

  By \autoref{Eq_TreeModification_Distance},
  the homogeneity of $f_0$, and
  the interior gradient estimate \cite[Theorem~1.4]{ZhangZhongZhu2019:QuantitativeGradientEstimates},
  the rescalings $\paren{R^{-\mu}R^*\alpha_f}^{\otimes 2}$ are locally uniformly bounded in $L^\infty$.
  By \cite[Corollary~2.4 and Proposition~2.5]{LiPariseZhang2026},
  these are locally uniformly bounded in $C^{0,\beta}$ for some $\beta > 0$.
  Consequently,
  $\paren{R^{-\mu}R^*\alpha_f}^{\otimes 2}$ locally uniformly converges to $\alpha_{f_0}^{\otimes 2}$ as $R$ tends to $\infty$.
  
  If $\BranchingLocus{\alpha_f}$ were empty,
  then $\alpha_f$ would be an ordinary harmonic $1$--form on $\R^d$ and a subsequence of the rescalings $R^{-\mu}R^*\alpha_f$ would converge to an ordinary harmonic $1$--form $\alpha_{f,\infty}$ satisfying $\alpha_{f,\infty}^{\otimes 2} = \alpha_{f_0}^{\otimes 2}$.
  This, however, implies $\BranchingLocus{\alpha_{f_0}} = \BranchingLocus{\alpha_{f,\infty}} = \emptyset$.
\end{proof}

\section{Smoothing the tetrahedral model}
\label{Sec_SmoothingTetrahedral}

This section explains that the harmonic $\ZModTwoZ$ $1$--form $\AlphaTetrahedralSmoothed$ obtained in \autoref{Exa_TetrahedralInputForTreeModification} is indeed non-degenerate.
By \cite[Theorem 1]{LiPariseZhang2026},
it suffices to prove that the frequency $\Frequency{\AlphaTetrahedralSmoothed}{x}{0}$ attains the lower bound $\frac12$,
asserted in \cite[Proposition~2.8]{LiPariseZhang2026},
at every $x \in \BranchingLocus{\AlphaTetrahedralSmoothed}$.

By construction,
there is an upper bound.

\begin{prop}
  \label{Prop_FrequencyUpperBound}
  Let $T_0$ be an $\R$--tree obtained by attaching finitely many rays to a central vertex $o$,
  $T$ a complete $\R$--tree and
  $\VertexSplitting \co T_0 \to T$ a $1$--Lipschitz map.
  If $f_0 \co \R^d \to T_0$ is non-constant, harmonic, and homogeneous of degree $\mu > 0$,
  $f \co \R^d \to T$ is non-constant and harmonic,
  and
  \begin{equation*}
    \sup_{x \in \R^d} d\paren{f(x),\VertexSplitting \circ f_0(x)} < \infty,
  \end{equation*}
  then,
  for every $x \in \R^d$ and $r \geq 0$,
  \begin{equation*}
    \Frequency{\alpha_f}{x}{r} \leq \mu-1.
  \end{equation*}
\end{prop}

\begin{proof}
  By \cite[(2.12) and (2.13)]{LiPariseZhang2026},
  it suffices to obtain an upper bound on the growth rate of $\abs{\alpha_f}$.
  The latter follows from the interior gradient estimate
  \cite[Theorem~1.4]{ZhangZhongZhu2019:QuantitativeGradientEstimates};
  indeed,
  for every $R \geq 1$,
  \begin{equation}
    \label{Eq_GradientGrowth}
    \sup_{x \in B_R(0)} \abs{\alpha_f}(x)
    = \sup_{x \in B_R(0)} \abs{\rd f}(x)
    \lesssim_{f_0,f}
    R^{-1}  \sup_{x \in B_{2R}(0)} d(f(x),\VertexSplitting(o))
    \lesssim_{f_0,f,\VertexSplitting} R^{\mu-1}.
    \qedhere
  \end{equation}
\end{proof}

As shall be explained in the proof of \autoref{Thm_Tetrahedral} below,
$\AlphaTetrahedral$ is homogeneous of degree $\mu_\rT < 2$.
This suffices provided the branching locus is contained in a hypersurface.

\begin{prop}
  \label{Prop_HypersurfaceContainment=>LargeFrequencyGap}
  Let $(X,g)$ be a Riemannian manifold,
  $\alpha \in \Omega^1\paren{X\setminus\BranchingLocus{\fl},\fl}$ a harmonic $\ZModTwoZ$ $1$--form, and
  $x \in \BranchingLocus{\fl}$.
  If  
  $\Frequency{\alpha}{x}{0} < 1$
  and a neighbourhood of $x \in \BranchingLocus{\fl}$ is contained in a hypersurface,
  then
  $\Frequency{\alpha}{x}{0} = \frac12$.
  In particular, $\alpha$ is non-degenerate in a neighbourhood of $x$.
\end{prop}

\begin{proof}
  By the blow-up construction \cite[Theorem~2.6]{LiPariseZhang2026},
  it suffices to consider the situation in which
  $(X,g)$ is Euclidean space $\R^d$,
  $x = 0$,
  $\alpha$ is homogeneous of degree $\nu + 1$ with $\nu \coloneq \Frequency{\alpha}{x}{0}$,
  and $\BranchingLocus{\fl}$ is contained in the hyperplane $H \coloneq \set[\big]{ x \in \R^d : x_1 = 0 }$.

  Trivialise $\fl$ over $\R_\pm^d \setminus \BranchingLocus{\fl}$ with $\R_\pm^d \coloneq \set[\big]{ x \in \R^d : \pm x_1 \geq 0}$ and identify $\alpha_\pm \coloneq \alpha|_{\R_\pm^d \setminus \BranchingLocus{\fl}} \in \Omega^1\paren{\R_\pm^d \setminus \BranchingLocus{\fl}}$.
  Denote by $\rho \in \Orthogonal(d)$ the reflection across $H$.
  There is a choice of sign for which
  \begin{equation*}
    \beta \coloneq \alpha_+ \pm \rho^*\alpha_-
  \end{equation*}
  does not vanish identically.
  By construction,
  for every component $C$ of $H \setminus \BranchingLocus{\fl}$,
  either
  \begin{equation*}
    \beta|_C = 0
    \qorq
    \paren{i_{\del_{x_1}}\beta}|_C = 0.
  \end{equation*}
  Moreover,
  $\beta$ is harmonic and homogeneous of degree $\nu+1$.

  Set $S_+^{d-1} \coloneq S^{d-1} \cap \R_+^d$.
  Since $\beta$ is harmonic,
  for every $v \in H$,
  \begin{equation*}
    \paren{\Delta_{S^{d-1}} - \nu(\nu+d-2)} \paren{i_v\beta}|_{S_+^{d-1}} = 0.
  \end{equation*}
  On $\del S_+^{d-1}$,
  $i_v\beta$ satisfies either Dirichlet or Neumann boundary conditions.
  Therefore,
  by integration by parts,
  \begin{equation*}
    \int_{S_+^{d-1}} \abs{\nabla i_v\beta}^2 = \nu(\nu+d-2)\int_{S_+^{d-1}} \abs{i_v\beta}^2.
  \end{equation*}
  The branching locus does not contribute,
  because $i_v\beta \in W^{1,2}\paren{S_+^{d-1}\setminus \BranchingLocus{\fl}}$,
  by homogeneity, 
  and $\abs{\beta}$ vanishes on $\BranchingLocus{\fl}$.
  By the sharp Poincaré inequality \cite[Section~II.4]{Chavel1984},
  \begin{equation*}
    (d-1)\int_{S_+^{d-1}} \abs{i_v\beta - \overline{i_v\beta}}^2
    \leq
    \nu(\nu+d-2)\int_{S_+^{d-1}} \abs{i_v\beta}^2
    \qwithq
    \overline{i_v\beta}
    \coloneq
    \fint_{S_+^{d-1}} i_v\beta.
  \end{equation*}
  Since $\nu < 1$,
  $\nu(\nu+d-2) < d-1$.
  Therefore,
  if $\overline{i_v\beta} = 0$,
  then $i_v\beta = 0$;
  hence,
  $\sL_v \beta = \rd i_v\beta = 0$.

  Set
  \begin{equation*}
    \Pi \coloneq \ker \paren{ v \mapsto \overline{i_v\beta} } \subseteq H.
  \end{equation*}
  Evidently, $\dim \Pi \geq d-2$.  
  Consequently, the problem reduces to the case $d = 2$.
  Since $\beta$ is harmonic and homogeneous of degree $\nu + 1$,
  there is a $c \in \C^\times$ such that
  $\beta = \Re\paren{c z^\nu \rd z}$.
  The boundary conditions enforce that $c(\pm\iu)^\nu \in \R \cup \iu\R$.
  This implies
  $\nu \in \frac12\Z$;
  hence, $\nu = \frac12$.
  The local non-degeneracy follows from \cite[Theorems~1 and~2]{LiPariseZhang2026}.
\end{proof}

\begin{remark}
  \label{Rmk_HypersurfaceContainment=>LargeFrequencyGap}
  The example discussed in \citet[Proposition~1.7]{FernandezRealRosOton2021:Signorini} shows that \autoref{Prop_HypersurfaceContainment=>LargeFrequencyGap} is false with
  $\Frequency{\alpha}{x}{0} \leq 1$ instead of the strict inequality.
\end{remark}

The following straightforward observation is useful to verify the hypothesis of \autoref{Prop_HypersurfaceContainment=>LargeFrequencyGap}.

\begin{prop}
  \label{Prop_CriteriaForHypersurfaceContainment}
  Let
  $G \leq \rO(d)$ be a finite reflection group,
  $Q \subseteq \R^d$ a closed fundamental chamber,
  $T$ an $\R$--tree equipped with an isometric $G$--action,
  $f \co \R^d \to T$ harmonic and $G$--equivariant,
  $x \in Q$, and
  $r > 0$.
  If
  $B_r(x) = \Stab{G}{x} \cdot \paren{B_r(x) \cap Q}$ and
  $f(B_r(x) \cap Q) \subseteq T$ is contained in a geodesic of $T$,
  then
  \begin{equation*}
    \SingularSet{f} \cap B_r(x)
    \subseteq
    \bigcup_{\rho \in \diamondsuit}
    \FixedPointSet{\rho}{\R^d}
  \end{equation*}
  with
  \begin{equation*}
    \diamondsuit
    \coloneq
    \set[\big]{ \rho \in \Stab{G}{x} :\rho ~\text{is a reflection acting non-trivially on}~ f(B_r(x)) }.
  \end{equation*}
\end{prop}

\begin{proof}
  This follows by direct inspection.
\end{proof}

\begin{proof}[Proof of \autoref{Thm_Tetrahedral}]
  Let $f$ be as in \autoref{Exa_TetrahedralInputForTreeModification} and recall that $\AlphaTetrahedralSmoothed = \alpha_f$.

  \begin{step}
    $\BranchingLocus{\AlphaTetrahedralSmoothed}$ is contained in a hypersurface.
  \end{step}

  By \autoref{Eq_BranchingWithinSingular},
  it suffices to prove that $\SingularSet{f}$ is contained in a hypersurface.
  The tree $T$ has precisely two vertices: $\VertexSplitting(e_{D_2})$ and $\VertexSplitting(e_{D_4})$;
  see \autoref{Fig_TetrahedralVertexSplitting}.
  Therefore,
  \begin{equation*}
    \SingularSet{f} \subseteq f^{-1}\paren{\VertexSplitting(e_{D_2})} \amalg f^{-1}\paren{\VertexSplitting(e_{D_4})}.
  \end{equation*}
  Since $S$ is a geodesic
  and $\rho_x$ and $\rho_y$ are the unique reflections acting non-trivially near $\VertexSplitting(e_{D_2})$ and $\VertexSplitting(e_{D_4})$ respectively,
  the assertion follows from \autoref{Prop_CriteriaForHypersurfaceContainment}.

  \begin{step}
    For every $x \in \R^3$,
    $\Frequency{\AlphaTetrahedralSmoothed}{x}{0} < 1$.
  \end{step}
  
  The spherical triangle $D_1$ is strictly contained in the hemisphere $H \coloneq \set[\big]{ x \in S^2 : \inner{x}{v_1} < 0 }$ with $\lambda_1(H) = 2$ and strictly contains the spherical cap
  \begin{equation*}
    C
    \coloneq
    \set[\big]{ x \in S^2 : \inner{x}{v_1/\abs{v_1}} < -1/\sqrt{3} }
  \end{equation*}
  with $\lambda_1(C) = 6$ and positive eigenfunction $\phi(x) \coloneq 3\inner{x}{v_1/\abs{v_1}}^2 - 1$.
  Therefore,
  $2 < \lambda_1(D_1) < 6$.
  Since $\mu_\rT(\mu_\rT+1) = \lambda_1(D_1)$, it follows that $1 < \mu_\rT < 2$.
  Consequently,
  by \autoref{Prop_FrequencyUpperBound},
  \begin{equation*}
    \Frequency{\AlphaTetrahedralSmoothed}{x}{0} \leq \mu_\rT-1 < 1.
  \end{equation*}

  By the above and \autoref{Prop_HypersurfaceContainment=>LargeFrequencyGap},
  $\AlphaTetrahedralSmoothed$ is non-degenerate.
  The frequency bound also rules out ordinary zeros of $\AlphaTetrahedralSmoothed$.
  
  \begin{step}
    $\AlphaTetrahedralSmoothed$ is asymptotic to $\AlphaTetrahedral$ and has non-empty branching locus.
  \end{step}

  This is an immediate consequence of \autoref{Prop_VertexSplittingAsymptotics}.
\end{proof}

A moment's thought shows that the graph
\begin{equation*}
  L_0 \coloneq
  \set[\big]{
    (x;\xi) \in T^*\R^3
    :
    \xi^{\otimes 2} = \AlphaTetrahedral^{\otimes 2}(x)
  }
\end{equation*}
is topologically a cone over $T^2$.
In a sense,
$\AlphaTetrahedralSmoothed$ smooths this by Dehn filling.

\begin{prop}
  \label{Prop_TetrahedralSmoothed_BranchingLocus}
  The branching locus of $\AlphaTetrahedralSmoothed$ consists of two properly embedded real analytic copies of $\R$;
  moreover,
  the graph
  \begin{equation*}
    L
    \coloneq
    \set[\big]{
      (x;\xi) \in T^*\R^3
      :
      \xi^{\otimes 2} = \AlphaTetrahedralSmoothed^{\otimes 2}(x)
    }
  \end{equation*}
  is a submanifold diffeomorphic to $S^1\times\R^2$.
\end{prop}

\begin{proof}
  Identify $S$ in \autoref{Exa_TetrahedralInputForTreeModification} with $\R$ so that $\VertexSplitting(o)$ corresponds to $0$ and $\VertexSplitting(R_2)$ to $[0,\infty)$.
  Consider the even extension $u \co \R^3 \to \R$ of $f|_Q$ defined by
  \begin{equation*}
    u(x,y,z) \coloneq f|_Q(\abs{x},\abs{y},z).
  \end{equation*}
  By construction, $u \leq 1$ on $\set{0} \times \R^2$.
  The symmetry $\sigma \in \rO(3)$ defined by $\sigma(x,y,z) \coloneq (y,x,-z)$ acts as $(13)(24)$, that is, it interchanges the two pairs of rays in the splitting.
  By \autoref{Rmk_SpectralEquipartitionTaubesWu} and uniqueness of the Dirichlet minimisers in the proof of \autoref{Prop_TreeModification}, $u\circ \sigma = -u$.
  By the proof of \autoref{Thm_Tetrahedral} and \cite[Theorem~1]{LiPariseZhang2026},
  \begin{equation*}
    \BranchingLocus{\AlphaTetrahedralSmoothed}=\Gamma\amalg \sigma\Gamma
    \qwithq
    \Gamma\subseteq \set[\big]{ (0,y,z) \in \R^3 : u(0,y,z) = 1 }
  \end{equation*}
  a non-empty closed real analytic one-dimensional submanifold of $\R^3$.

  \begin{step}
    \label{Pf_Prop_TetrahedralSmoothed_BranchingLocus_Step_Monotone}
    $u$ is monotone in $z$.
  \end{step}

  Since $\rd u$ lifts $\AlphaTetrahedralSmoothed$ on $Q^\circ$ and $\del_z$ is tangent to both facets of $Q$,
  $\del_zu$ is continuous.
  Since
  \begin{equation*}
    \abs{\del_zu} = \abs{i_{\del_z}\AlphaTetrahedralSmoothed},
  \end{equation*}
  $\abs{\del_zu}$ is subharmonic.
  By \autoref{Eq_GradientGrowth} and since $\mu_\rT - 1 < 1$,
  it has sublinear growth.
  Therefore,
  by \cite[Corollary to Theorem~3]{FriedlandHayman1976:SubharmonicGrowth},
  the superlevel set
  $\set[\big]{ x \in \R^3 : \abs{\del_zu}(x) > 0 }$ is connected.
  By continuity,
  $\del_zu$ has a fixed sign;
  hence,
  $u$ is monotone in $z$.

  \begin{step}
    There is a continuous function
    $h \co \R \to \R$
    such that
    $\Gamma = \set[\big]{ (0,y,h(y)) : y\in \R }$.
  \end{step}

  The following discussion shows that $y \co \Gamma \to \R$ is proper and injective;
  hence, a homeomorphism.

  If $y \co \Gamma \to \R$ is not proper,
  then there is a divergent sequence $(0,y_n,z_n) \in \Gamma^\N$ with $(y_n)$ bounded.
  After passing to a subsequence,
  $\lim_{n \to \infty} (0,y_n/\abs{z_n},z_n/\abs{z_n}) = (0,0,\pm 1)$;
  hence,
  by \autoref{Thm_Tetrahedral},
  $\AlphaTetrahedral(0,0,\pm 1) = 0$---contradicting \autoref{Rmk_PolytopeZeroSet}.

  If $y \co \Gamma \to \R$ is not injective,
  then,
  by symmetry,
  there are $(0,y,z_1),(0,y,z_2) \in \Gamma \cap Q$ with $z_1 < z_2$.
  The derivative $\rd(u|_Q)$ extends continuously from $Q^\circ$ to $Q$ as a lift of $\AlphaTetrahedralSmoothed$.
  By \autoref{Pf_Prop_TetrahedralSmoothed_BranchingLocus_Step_Monotone},
  for every $z \in [z_1,z_2]$,
  $u(0,y,z) = 1$;
  moreover,
  for every $v \in Q^\circ$, the function
  \begin{equation*}
    [z_1,z_2] \ni z \mapsto
    \rd(u|_Q)_{(0,y,z)}(v)
    =
    \lim_{t \downarrow 0} \frac{u((0,y,z)+t v)-1}{t}
  \end{equation*}
  is monotone and vanishes at $z_1$ and $z_2$.
  Therefore, for every $z \in [z_1,z_2]$, $(0,y,z) \in \Gamma$.
  Since $\Gamma$ is analytic and closed,
  $\set[\big]{ (0,y,z) : z \in \R } \subseteq \Gamma$---%
  contradicting properness.

  \begin{step}
    $L$ is diffeomorphic to $S^1\times\R^2$.
  \end{step}

  By \cite[Proposition~B.2]{HeRzemienieckiWalpuski2026} and since $\AlphaTetrahedralSmoothed$ has no ordinary zeros,
  $L$ is a smooth submanifold of $T^*\R^3$ and the restriction of the projection map $\pi \co T^*\R^3 \to \R^3$ to $L$ is a branched double cover with branching locus $\BranchingLocus{\AlphaTetrahedralSmoothed}$.

  Since $u \circ \sigma = -u$,
  $u(0) = 0$;
  hence,
  $h(0) \neq 0$.
  The homeomorphism
  \begin{align*}
    \R^3 &\to \R \times \C, \\
    (x,y,z) &\mapsto \paren*{x+y,\frac{y-x+\iu z}{x+y+\iu h(x+y)}}
  \end{align*}
  maps $\BranchingLocus{\AlphaTetrahedralSmoothed}$ to $\R \times \set{\pm 1}$.
  Therefore,
  the branched double cover $\pi \co L \to \R^3$ is equivalent to
  \begin{align*}
    \R\times\C^\times &\to \R\times\C, \\
    (t,\zeta) &\mapsto \paren*{t,\tfrac12(\zeta+\zeta^{-1})}.
  \end{align*}
  Consequently,
  $L$ is homeomorphic to $S^1 \times \R^2$.
  The assertion thus follows from the uniqueness of the smooth structure in dimension three
  \cites{Moise1952,Munkres1960}[Theorem~4.6]{Pardon2021}.
\end{proof}

\printbibliography

\end{document}